\documentclass[11pt,letterpaper]{article}
\usepackage{iftex}
\ifPDFTeX
  \usepackage[T1]{fontenc}
  \usepackage[utf8]{inputenc}
\fi
\usepackage{lmodern}
\usepackage[nopatch=footnote]{microtype}
\usepackage{amsmath,amssymb,amsthm,mathtools}
\usepackage[margin=24mm,top=20mm,bottom=22mm,footskip=11mm]{geometry}
\usepackage{indentfirst,etoolbox}
\usepackage{enumitem,tikz}
\usetikzlibrary{arrows.meta}
\definecolor{ink}{HTML}{194154}
\definecolor{sea}{HTML}{007874}
\definecolor{rust}{HTML}{A64710}
\newcommand{\lbl}{\mathcal L}
\newcommand{\ind}[1]{\{1,\ldots,#1\}}
\usepackage[pdfencoding=auto,psdextra]{hyperref}
\usepackage{bookmark}
\usepackage{setspace}
\allowdisplaybreaks[1]
\newtheorem{theorem}{Theorem}[section]
\newtheorem{lemma}[theorem]{Lemma}

\newtheorem{conjecture}{Conjecture}

\makeatletter
\renewcommand{\@fnsymbol}[1]{\@arabic{#1}}
\makeatother

\hypersetup
{
	colorlinks=true,
	linkcolor=blue,
	filecolor=blue,
	urlcolor=blue,
	citecolor=blue,
}
\setlist[enumerate]{leftmargin=*,itemsep=3pt,topsep=5pt,parsep=0pt}
\newtheorem{claim}{Claim}

\AtBeginEnvironment{lemma}{\setcounter{claim}{0}}
\AtBeginEnvironment{proposition}{\setcounter{claim}{0}}
\newcommand{\arxiv}[1]{\href{https://arxiv.org/abs/#1}{arXiv:#1}}
\hypersetup{pdfauthor={Jifu Lin and Xiaolin Wang},pdftitle={Hamiltonicity of Induced Subgraphs versus Longest Cycles and Paths}}
\title{\vspace{-1.2em}\Large\bfseries
    Hamiltonicity of Induced Subgraphs\\versus Longest Cycles and Paths}
\author{Jifu Lin\thanks{Corresponding author. School of Mathematical Sciences, East China Normal University, Shanghai, China. E-mail: jifulin01@163.com.}\quad\quad
	Xiaolin Wang\thanks{School of Mathematics and Statistics, Fuzhou University, Fuzhou 350108, China. E-mail: xiaolinw92@163.com.}}
\date{}
\begin{document}
\maketitle
\vspace{-2.5em}
\begin{abstract}
For each fixed integer $k\ge2$ and every sufficiently large integer $n$,
we construct an $n$-vertex graph of circumference $n-k$ in which deleting any $k$
vertices leaves a Hamiltonian graph. For the same $k$ and $n$, we also construct an
$n$-vertex graph whose longest paths have exactly $n-k$ vertices and in which deleting
any $k$ vertices leaves a traceable graph.

These results disprove both conjectures of Grünbaum (1974) concerning longest cycles and
longest paths. In addition, our construction for longest cycles gives a negative answer to
the question of Katona, Kostochka, Pach and Stechkin (1989) asking whether a graph must be
Hamiltonian if all its induced subgraphs of a prescribed order $h$, where $n/2<h<n-1$,
are Hamiltonian.

For every fixed integer $C\ge2$ and all sufficiently large $n$, the graphs in
each construction can be chosen successively from order $n$ to order $Cn$.
Each step adds one vertex and changes only $O_{k,C}(1)$ edges. All changes
between old vertices are covered by a set of $k$ old vertices, and this
bound is best possible.
\end{abstract}

\noindent\textbf{Keywords.} Longest cycles, longest paths, Hamiltonicity, hypohamiltonian graphs.

\section{Introduction}
All graphs are finite, simple and undirected. A graph is Hamiltonian
if it has a spanning cycle and traceable if it has a spanning path.
The study of vertices missed by longest paths goes back to Gallai
\cite{gallai}, who asked whether all longest paths of a connected graph
must share a vertex. Walther \cite{walther} gave a negative answer and constructed a connected
graph in which each vertex is missed by some longest path.

For $1\le j\le k$, an $n$-vertex graph belongs to $\Gamma(j,k)$
if its longest cycles have $n-k$ vertices and every set of $j$
vertices is missed by some longest cycle. We define $\Pi(j,k)$
in the same way for paths, with $n-k\ge2$ as in \cite{jhigh}.
In particular, $G\in\Gamma(k,k)$ if and only if $G$ has
circumference $n-k$ and $G-S$ is Hamiltonian for every $k$-set
$S\subseteq V(G)$. The analogous characterization of $\Pi(k,k)$
uses Hamilton paths.

In 1974, Gr\"unbaum \cite{grunbaum} proposed the following
conjecture concerning longest cycles and longest paths.

\begin{conjecture}\label{conj:grunbaum}
For every integer $k\ge2$, both $\Gamma(k,k)$ and $\Pi(k,k)$
are empty.
\end{conjecture}

For a fixed positive integer $j$, a natural question is to
determine the smallest integer $k$ for which $\Gamma(j,k)$
is nonempty. The same question arises for $\Pi(j,k)$.
T.~Zamfirescu \cite{tz} studied these questions under various
connectivity assumptions. In particular, he constructed graphs
in $\Gamma(2,12)$ and $\Pi(2,29)$.

The classes $\Gamma(1,1)$ and $\Pi(1,1)$ consist of the
hypohamiltonian and hypotraceable graphs, respectively. The Petersen
graph is hypohamiltonian. Horton found a hypotraceable graph of order
40 in 1973 \cite{jbip}, and Thomassen \cite{thom74} constructed
hypotraceable graphs from hypohamiltonian graphs.

Thomassen \cite{thom78} also conjectured that $\Gamma(2,2)$ is empty.
He observed that deleting any vertex from a graph in $\Gamma(2,2)$
must leave a hypohamiltonian graph. A related problem for $k=2$
concerns the deletion of adjacent pairs of vertices \cite{cz1}.
Thomassen \cite{thom76} constructed planar hypohamiltonian graphs.
Subsequently, Goedgebeur, Renders, Wiener and C.~T.~Zamfirescu
\cite{grwz} constructed planar hypohamiltonian graphs that become
Hamiltonian upon deletion of the ends of any edge.

More generally, if $G\in\Gamma(k,k)$ and $T$ is any set of $k-1$
vertices, then $G-T$ has $n-k+1$ vertices, while every cycle in it
has at most $n-k$ vertices. Thus $G-T$ has no Hamilton cycle, but
deleting any further vertex leaves a Hamiltonian graph. Hence $G-T$
is hypohamiltonian. Similarly, $G-T$ is hypotraceable if
$G\in\Pi(k,k)$. Jooken constructed bipartite hypotraceable graphs
\cite{jbip} and hypohamiltonian and hypotraceable graphs of arbitrarily
high connectivity \cite{jhigh}. The difficulty here is to obtain
the required property for every choice of $T$ in a single graph.
C.~T.~Zamfirescu \cite{cz23} studied an asymptotic relaxation of
Gr\"unbaum's cycle conjecture. For any fixed positive integers
$c$ and $k$, he constructed an infinite family of $c$-connected
graphs of order $n$ and circumference $n-k$ in which the proportion
of $k$-sets missed by some longest cycle tends to one as $n$
tends to infinity.

More recently, Kashima, Ozeki and Zhang \cite{koz} proved
that every graph in $\Gamma(k,k)$ has at least $k^2+2k+3$
vertices and every graph in $\Pi(k,k)$ has at least
$k^2+2k+2$ vertices.

In this paper, we disprove Conjecture~\ref{conj:grunbaum}
for every integer $k\ge2$. Our main result is the following.

\begin{theorem}\label{main}
For every integer $k\ge2$ there exists an integer $n_0(k)$ such that for every integer
$n\ge n_0(k)$, each of $\Gamma(k,k)$ and $\Pi(k,k)$ contains a graph of order $n$.

Moreover, for each fixed integer $C\ge2$ and all sufficiently large $n$ depending
on $k$ and $C$, in either class one can choose graphs $G_n,\ldots,G_{Cn}$ with
$V(G_m)=\{1,\ldots,m\}$ such that
\[
  |E(G_{m+1})\mathbin{\triangle} E(G_m)|=O_{k,C}(1)
  \qquad(n\le m<Cn).
\]
At each step all changed edges between old vertices meet a set of $k$ old
vertices. The bound $k$ is best possible.
\end{theorem}

Since a cycle or path avoiding $j$ prescribed vertices misses at least
$j$ vertices, we must have $k\ge j$. Theorem~\ref{main} shows that for
every fixed $j\ge2$, the least $k$ for which $\Gamma(j,k)$ is nonempty
is $j$. The same holds for $\Pi(j,k)$. In particular, the proportion
considered by C.~T.~Zamfirescu \cite{cz23} can equal one for
all sufficiently large $n$.

In 1989, Katona, Kostochka, Pach and Stechkin \cite{kkps}
asked whether an $n$-vertex graph must be Hamiltonian if
every induced subgraph of a prescribed order $h$, where
$n/2<h<n-1$, is Hamiltonian. Dirac's theorem \cite{dirac}
implies an affirmative answer for $h\le n/2+2$. The case
$h=n-2$ was also raised by van Aardt, Burger, Frick, Llano
and Zuazua \cite{va}. Theorem~\ref{main} answers the question
of Katona et al.\ in the negative by providing counterexamples
of every sufficiently large order for each fixed difference
$n-h\ge2$.

%\medskip
%\noindent\textit{Proof sketch.} 
%We first construct an auxiliary graph $H$ based on the Hamming graph on $(\mathbb Z/r\mathbb Z)^{m^3}$, where $r=10^4k^2$ and $m$ is sufficiently large. For every pair of vertices at Hamming distance at most one, we attach several pairs of internally vertex-disjoint paths of the same lengths, with one path rooted at each vertex of the pair.  Then we replace each vertex by a clique of the same order and completely join two such cliques whenever their corresponding vertices are adjacent.  This gives the auxiliary graph $H$.

\medskip
\noindent\textit{\bfseries Proof sketch.}
We first construct an auxiliary graph $H$ based on the Hamming graph on
$(\mathbb Z/r\mathbb Z)^\ell$, where $\ell$ depends on the prescribed order.
For each vertex of $H$, we construct a corresponding subgraph,
called a \emph{unit}, with the same basic ring structure. For every
edge of $H$, we add some \emph{designated} edges between the corresponding
units. We also introduce additional
vertices, called \emph{reserves}. For each unit, we select several
reserves and join them to selected vertices of that unit. We call these edges \emph{contacts}.  The resulting graph is $Y$.

The main idea is to design the designated edges and contacts to
serve two purposes. First, the contacts must provide enough choices
to repair the units after deleting any $k$ vertices. Second, the
separation properties of the contacts, together with the ring
structure and designated edges, must prevent longer cycles.

For every $k$-set $S$, we use the contacts to repair the affected
units and construct a $2$-factor $F_S$ of $Y-S$. The designated edges allow us
to merge the cycles of $F_S$ by switching matchings within the units,
obtaining a Hamilton cycle of $Y-S$.

Finally, suppose that $Y$ contains a cycle $Z$ missing fewer than
$k$ vertices. The structure of $H$ guarantees a large connected
component $Q$ consisting of vertices corresponding to units that
are fully covered by $Z$ and have no edges of $Z$ joining them to
reserves. The ring structure and designated edges ensure that all
these units determine the same proposed deletion set $S$ and the
same local repair instructions. We compare $Z$ with the prescribed
designated edges across cuts of $H$. Parity and the separation of
contacts force the prescribed repairs. This allows us to verify that
$S$ is an actual $k$-set and that $Z$ has no edge between $S$ and its
complement, a contradiction.

For the path version, we modify the construction by making a
specified reserve $z$ universal and considering only deletion
sets avoiding $z$. The required graph is then $Y-z$, since
deleting $z$ from a cycle gives a path, and any path of $Y-z$
with at least two vertices can be closed into a cycle through $z$.

The rest of the paper is organized as follows. In Section~\ref{sec:obstruction},
we construct the auxiliary graph $H$ and establish the structural
properties needed to exclude longer cycles. In Section~\ref{sec:contacts},
we construct the contact edges and prove their separation properties.
In Section~\ref{sec:rings}, we define the ring structure of the units
and describe how cycles make binary choices within them. In
Section~\ref{sec:plans}, we show how to choose repair edges and routes
for an arbitrary $k$-set. Finally, in Section~\ref{sec:finish},
we realize the required choices by designated edges, complete the
construction of $Y$, and prove the main theorem.

\section{The auxiliary graph and the local extension}\label{sec:obstruction}

Fix integers $k,C\ge2$. We prove the second assertion of Theorem~\ref{main}
directly. Its first assertion follows by taking $C=2$ and retaining the
initial graph in each class.

\subsection{Changes at one step}\label{sec:step}

First consider any two graphs $G_m,G_{m+1}$ in the same one of the two classes,
with vertex sets as in the theorem. Suppose that a set of at most $k-1$ old vertices
meets every newly added edge between old vertices. Enlarge it to a
$(k-1)$-set $T$ of old vertices. Deleting $T$ and the new vertex from $G_{m+1}$
leaves a spanning cycle or path on $m-k+1$ vertices. All its edges belong to
$G_m$, contrary to the defining upper bound. Thus even the added edges
between old vertices require at least $k$ vertices to cover them.

\begin{figure}[htbp]
\centering
\begin{tikzpicture}[x=1cm,y=1cm,font=\small,
 pt/.style={circle,draw=ink,fill=white,minimum size=6.6mm,inner sep=.3pt},
 g/.style={pt,fill=sea!9,draw=sea!85!black},
 bank/.style={draw=sea!70!black,fill=sea!5,rounded corners=2pt,minimum width=17mm,minimum height=5.5mm,font=\footnotesize},
 bond/.style={densely dashed,draw=sea!85!black,thick},
 link/.style={line width=.8pt,draw=ink}]
\foreach \off/\t/\tag in {0/t/0,-2.16/{t+1}/1}{
 \begin{scope}[shift={(0,\off)}]
 \node[anchor=east,text=ink] at (-.55,0) {State $\t$};
 \node[pt] (l\tag) at (0,0) {$3$};
 \node[g] (a\tag) at (1.55,0) {$g_1$};
 \node[g] (b\tag) at (4.3,0) {$g_k$};
 \node[pt] (d\tag) at (8.25,0) {$y$};
 \node[anchor=west,font=\footnotesize] at (9.05,0) {unchanged tail};
 \draw[link] (l\tag)--(a\tag)--node[fill=white,inner sep=1pt] {$\cdots$} (b\tag);
 \draw[link] (d\tag)--(9.05,0);
 \node[bank] (pa\tag) at (1.55,-.96) {$C_{1,\t}$};
 \node[bank] (pb\tag) at (4.3,-.96) {$C_{k,\t}$};
 \draw[bond] (a\tag)--(pa\tag) (b\tag)--(pb\tag);
 \end{scope}
}
\draw[line width=1pt,rust] (b0)--node[above,font=\footnotesize] {subdivide} (d0);
\node[pt,draw=rust,fill=orange!20,text=rust] (w) at (6.28,-2.16) {$w$};
\draw[line width=1pt,rust] (b1)--(w)--(d1);
\node[bank,draw=rust,fill=orange!10] (pw) at (6.28,-3.12) {$C_w$};
\draw[bond,rust] (w)--(pw);
\end{tikzpicture}
\caption{Insert $w$ immediately after $g_k$ and switch the reserve neighbours of
each guard. Here $y$ is the former successor of $g_k$. A dashed line represents a
set of contacts. The sets $C_{j,t}$ belong to guard $g_j$ in state $t$.
Vertex $3$ is the fixed end of the path defined in Section~\ref{sec:block}.}
\label{fig:step}
\end{figure}
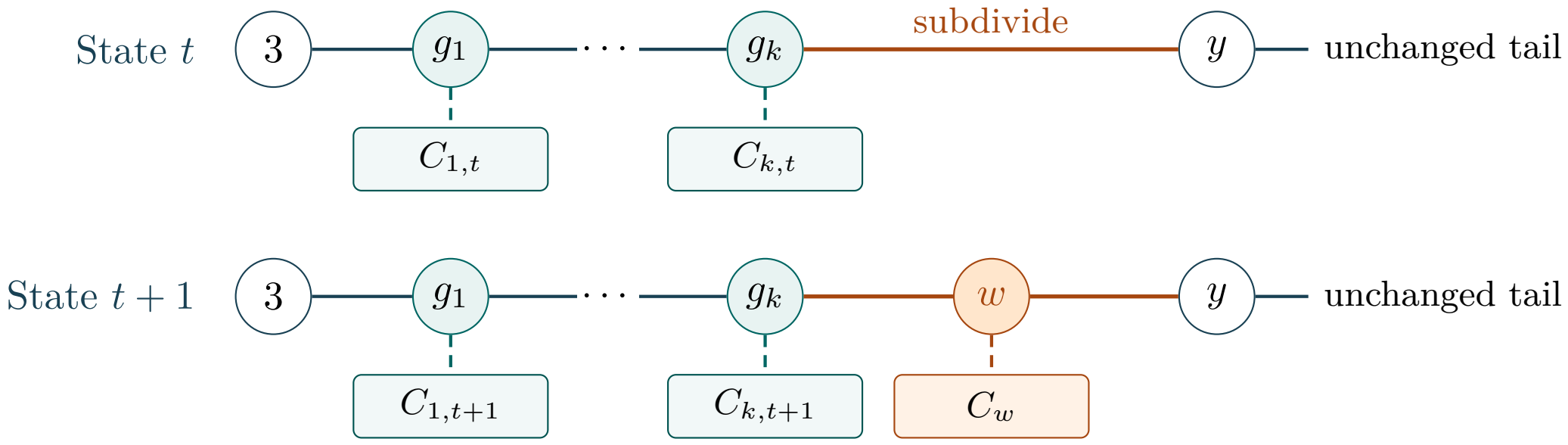

We attain this bound by building the graphs on a common collection of
\emph{blocks}. Each block contains a path with $k$ permanent internal vertices
$g_1,\ldots,g_k$, called \emph{guards}, followed by $t$ optional vertices.
We call $t$ the \emph{state} of the block. To increase it by one, subdivide the
edge immediately after $g_k$, give the new vertex its contacts, and switch each
guard to the set of contacts for the new state (Figure~\ref{fig:step}).
All other blocks keep their states. The graph at the start of the interval
is chosen as part of the construction.

The difficulty is to keep the same edges between units throughout these
changes. We allow a deletion plan to report the states of the blocks in which
repairs are needed. The contacts of a surviving guard certify its block's
state. If all its guards are deleted, they already account for the entire
deletion set. Section~\ref{sec:upper} deals separately with this case.

\subsection{The graph on the units}

Put $\delta=0$ for cycles and $\delta=1$ for paths. At order $m$ the graph
$Y$ has $m+\delta$ vertices. In the path version we make one reserve $z$
universal by adding all missing edges at $z$. These extra edges are not
contacts. The output is $Y$ for cycles and $Y-z$ for paths. A $k$-set of
vertices of $Y$ is \emph{admissible} if it avoids $z$ when present.

The minimum and maximum orders of a block will be $p=k+12$ and $M=(C+1)p$.
Set
\[
 r=10^5Mk^2,\qquad N=n+\delta,\qquad
 a=\lfloor\log_r N\rfloor,\qquad \ell=a-\lfloor\sqrt a\rfloor .
\]
We take $n$ sufficiently large in terms of $k,C$. All polynomial bounds below
are in $\ell$ for fixed $k,C$, uniformly over the states of the blocks.
Take one reserve for each of the
$R=r^\ell$ labels in $\lbl=(\mathbb Z/r\mathbb Z)^\ell$, with $z=0$ when present.
Form the Hamming graph by joining labels differing in one coordinate. For each unordered
adjacent or repeated
pair $\{u,v\}$, each index $i\in\ind r$ and each of $r$ alternatives, attach
two new paths of length $r+1$, one at each entry of the pair. Even for $u=v$
the paths share only their root. Call the resulting graph $B$.
Its vertices are \emph{positions}, labelled by their roots, with
$P=1+(r+1)r^2(\ell(r-1)+2)$ positions per label.

\begin{figure}[htbp]
\centering
\begin{tikzpicture}[x=1cm,y=1cm,
 base/.style={circle,draw=black!70,fill=white,minimum size=6.1mm,inner sep=0pt},
 dot/.style={circle,draw=teal!70!black,fill=teal!15,minimum size=2.7mm,inner sep=0pt},
 bead/.style={circle,fill=teal!75!black,minimum size=1.5mm,inner sep=0pt},
 pathline/.style={teal!75!black,line width=.85pt}]
\foreach \offset in {0,7.2}{
\begin{scope}[shift={(\offset,0)}]
\draw[pathline] (-2.85,0)--(2.85,0);
\node[dot] at (-2.85,0) {};
\node[dot] at (2.85,0) {};
\ifdim\offset pt=0pt\relax
\node[base] at (-.65,0) {$a$};
\node[base] at (.65,0) {$c$};
\node[font=\small] at (0,-.66) {Adjacent labels};
\else
\node[base] at (0,0) {$a$};
\node[font=\small] at (0,-.66) {Repeated label};
\fi
\foreach \side in {-1,1}{
\node[bead] at (2.40*\side,0) {};
\node[bead] at (1.12*\side,0) {};
\node[fill=white,inner sep=1.5pt] at (1.76*\side,0) {$\cdots$};
\node[font=\small] at (1.76*\side,.43) {$r+1$ edges};}
\end{scope}}
\end{tikzpicture}
\caption{The positions of a route for each type of pair. The two sites lie above the outermost
positions. In the repeated case they have the same owner.}
\label{fig:alternative}
\end{figure}
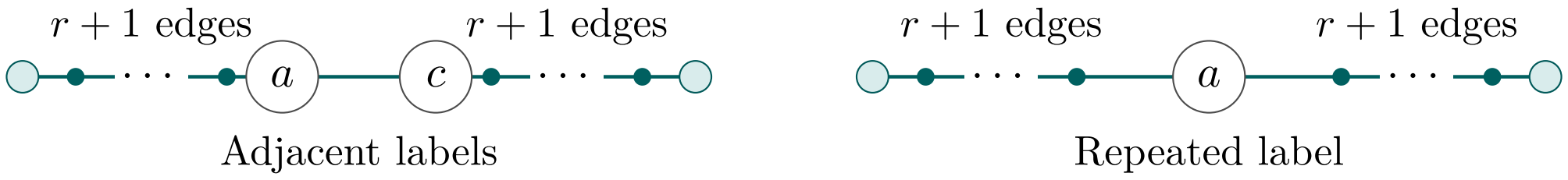

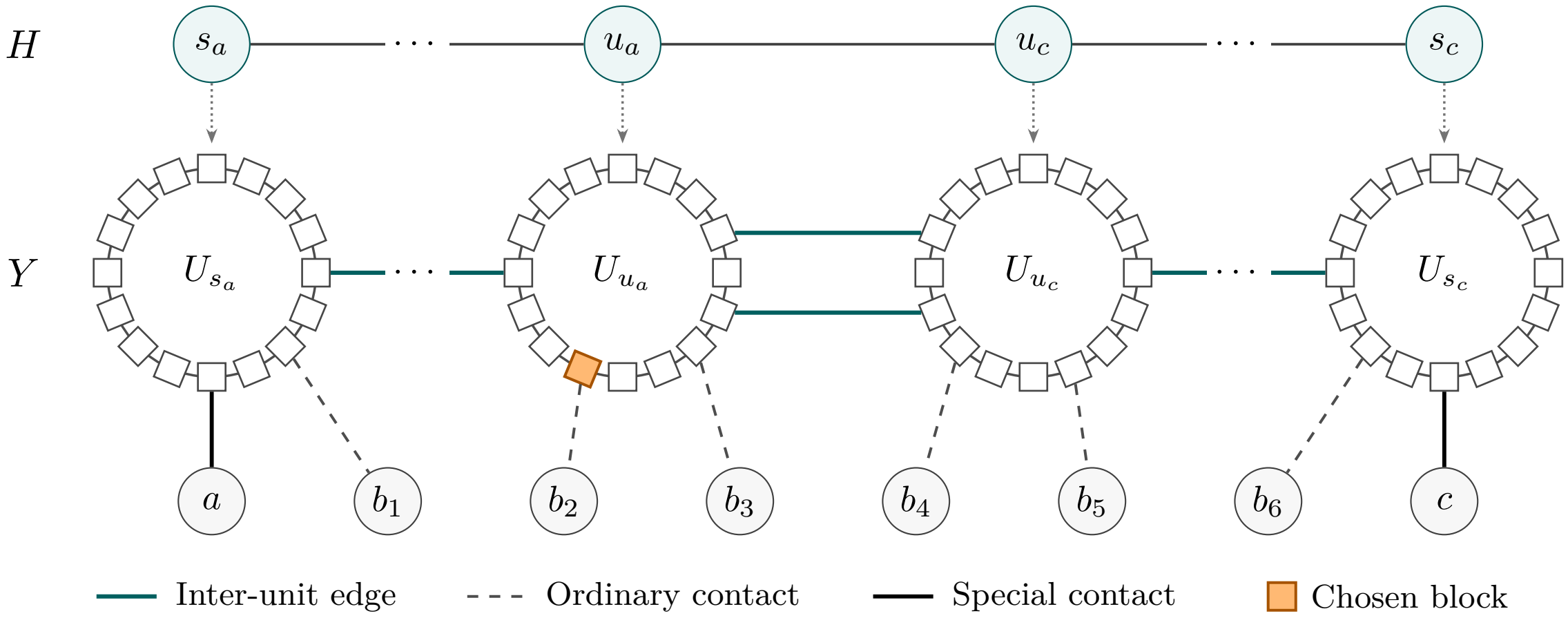
\begin{figure}[htbp]
\centering
\begin{tikzpicture}[x=.96cm,y=.96cm,font=\small,
 hvertex/.style={circle,draw=teal!70!black,fill=teal!7,minimum size=7.3mm,inner sep=0pt},
 proj/.style={-{Stealth[length=4pt]},densely dotted,draw=black!55,line width=.65pt},
 block/.style={rectangle,draw=black!72,fill=white,minimum size=2.65mm,inner sep=0pt,line width=.5pt},
 extra/.style={block,fill=orange!55,draw=orange!65!black,line width=.75pt},
 betweenunits/.style={draw=teal!75!black,line width=1.15pt},
 ordinary/.style={draw=black!70,dashed,line width=.75pt},
 special/.style={draw=black,line width=1.1pt},
 reserve/.style={circle,draw=black!75,fill=black!3,minimum size=6.4mm,inner sep=0pt},
 skipunits/.style={fill=white,inner xsep=2pt,inner ysep=0pt,text=black}]
\node[font=\normalsize] at (-1.88,2.28) {$H$};
\node[font=\normalsize] at (-1.88,0) {$Y$};
\foreach \pos/\id/\name/\root in {0/sa/s_a/0,4.1/ua/u_a/1,8.2/uc/u_c/0,12.3/sc/s_c/0}{
  \begin{scope}[shift={(\pos,0)}]
  \node[hvertex] (\id) at (0,2.28) {$\name$};
  \draw[proj] (\id.south) -- (0,1.29);
  \draw[black!70,line width=.65pt] (0,0) circle (1.04);
  \node at (0,0) {$U_{\name}$};
  \foreach \j in {0,...,15}{
    \pgfmathsetmacro{\ang}{22.5*\j}
    \node[block,rotate=\ang] (\id-\j) at (\ang:1.04) {};
  }
  \ifnum\root=1\relax
    \foreach \j in {11}{
      \pgfmathsetmacro{\ang}{22.5*\j}
      \node[extra,rotate=\ang] at (\ang:1.04) {};
    }
  \fi
  \end{scope}
}
\draw[black!75,line width=.7pt]
 (sa) -- node[skipunits] {$\cdots$} (ua) -- (uc) -- node[skipunits] {$\cdots$} (sc);
\draw[betweenunits] (sa-0) -- node[skipunits] {$\cdots$} (ua-8)
                    (uc-0) -- node[skipunits] {$\cdots$} (sc-8)
                    (ua-1) -- (uc-7) (ua-15) -- (uc-9);
\node[reserve] (a) at (0,-2.28) {$a$};
\node[reserve] (c) at (12.3,-2.28) {$c$};
\draw[special] (sa-12) -- (a) (sc-12) -- (c);
\foreach \j/\from in {1/sa-14,2/ua-11,3/ua-14,4/uc-10,5/uc-13,6/sc-10}{
  \node[reserve] (b\j) at ({12.3*\j/7},-2.28) {$b_{\j}$};
  \draw[ordinary] (\from) -- (b\j);
}
\begin{scope}[shift={(0,-3.23)},font=\footnotesize]
  \draw[betweenunits] (-1.15,0)--(-.55,0) node[right=1pt] {Inter-unit edge};
  \draw[ordinary] (2.55,0)--(3.15,0) node[right=1pt] {Ordinary contact};
  \draw[special] (6.60,0)--(7.20,0) node[right=1pt] {Special contact};
  \node[extra] at (10.68,0) {};
  \node[right] at (10.83,0) {Chosen block};
\end{scope}
\end{tikzpicture}
\caption{A route between two sites of distinct owners $a,c$. Each unit $U_x$
corresponds to a vertex $x$ of $H$. Ellipses omit intermediate units.
Only some blocks and contacts are shown. The step of Figure~\ref{fig:step}
may be applied in the shaded block without changing the edges between units.}
\label{fig:overview}
\end{figure}

Replace every position by a clique of $\ell^3$ numbered vertices and
completely join the cliques at adjacent positions to get $H$.
A \emph{route} of index $i$ follows the first unit at each position from tip to tip via the
roots, visiting a repeated root only once (Figure~\ref{fig:alternative}).
Orient each route by label order, using the two sides to break a tie.
Its two end units are \emph{sites}, owned by their root labels. Each site
belongs to just one route and distinct sites have distance at least $2r+2$ in $H$.
A site has a single \emph{special} contact to its owner (Figure~\ref{fig:overview}). All
other contacts are
ordinary. Unit addresses are triples of label, position within that label and
clique number. We use lexicographic orders throughout. The positions can be
listed by partner, index, alternative, side and distance, with the root first.
The maximum degree of $H$ is $O_{k,C}(\ell^4)$. A unit lies on at most
$O_{k,C}(\ell)$ routes, since each route through a root uses one of its
attached paths. Both its radius-$r$ ball and its routes can be listed in
polynomial time.

\begin{lemma}\label{giant}
If at most $2R+k-1$ units are red, the other units have a component $Q$
such that each component $D$ of $H-Q$ meets at most as many positions as it
has red units. Its diameter satisfies the same bound.
\end{lemma}
\begin{proof}
A position is empty if its whole clique is red. Join two independent uniform
positions by walking to the first root, changing coordinates in order and
walking from the second root to the destination. The labels of the two roots are independent
and uniform, as each
has $P$ positions. After any fixed number of coordinate changes, including
steps that leave a coordinate unchanged, the current label is still uniform. A visit to a
position entails a visit to its root, so the probability
of visiting any specified position is at most
\[
  (\ell+1)/R\le \ell^3/(2|V(B)|),
\]
since $2P(\ell+1)=O_{k,C}(\ell^2)$. At most $(2R+k-1)/\ell^3$ positions are empty, so the
probability of hitting any of them is at most $(2R+k-1)(\ell+1)/(R\ell^3)<1/2$.
Thus some fixed start reaches more than half the positions without hitting an
empty one. Let $Q$ be the corresponding nonred component.

For a position met by $D$ but not $Q$, starting there and ending in the positions
of $Q$ has probability greater than $1/(2|V(B)|)$. Such a walk hits an empty position, for
otherwise its nonred
units would connect the start to $Q$. The first empty position lies in $D$.
This is immediate for an empty start. Otherwise the preceding nonempty part
lifts to nonred units outside $Q$ starting in $D$, and all units at the first
empty position are joined to the last of them. Summing over disjoint starts and using the
displayed bound shows that the
number of these positions is at most $\ell^3$ times the number of empty positions
in $D$. Each remaining position of $D$ meets $Q$ and contributes a red unit in
$D$. Finally, paths between distinct positions in the projection of $D$ lift
with arbitrary ends in $D$, and units at one position are adjacent.
\end{proof}

\subsection{Room for consecutive orders}\label{sec:capacity}

The $L=RP\ell^3$ units all have the same number of blocks in cyclic order.
In each unit place $r$ sectors followed by $r$ single blocks called
\emph{selectors}, both in index order. Sector $i$ together with selector $i$
forms the \emph{support} of index $i$ in that unit. Each sector consists of
an initial pair of blocks, then $b^3$ groups of six blocks, then a final block.
We call the initial pair, each group of six, the final block and the selector
separate \emph{packets}. The groups of six will be used for the tests in
Section~\ref{sec:rule}.

Write $B_b=Lr(6b^3+4)$ for the total number of blocks. Choose $b$ to be
the largest positive integer with $R+pB_b\le N$. This is possible for
large $n$, since
\[
 \frac{N}{R}=r^{\lfloor\sqrt a\rfloor+O(1)},\qquad
 \frac{L}{R}=P\ell^3=O_{k,C}(\ell^4).
\]
These estimates and maximality give $\log b=\Theta_{k,C}(\sqrt\ell)$.
In particular $b$ eventually exceeds every fixed polynomial in $\ell$,
while each block number within a unit uses only $O_{k,C}(\sqrt\ell)$ bits.
As $B_{b+1}/B_b\to1$ and $R=o(N)$, the inequalities
$R+pB_b\le N<R+pB_{b+1}$ imply $pB_b\sim N$. Hence
\[
                  R+pB_b\le n+\delta\le Cn+\delta\le R+MB_b
\]
for all sufficiently large $n$. Each block has $p+t$ vertices, where $t$
can be chosen independently from $\{0,\ldots,Cp\}$. Thus increasing one
state at a time suffices to attain every order in this interval. It remains
to give one choice of the fixed edges that works for all states.

\section{Assigning contacts}\label{sec:contacts}

Give each block permanent vertex numbers, including numbers for its $Cp$
possible extra vertices. In state $t$ the extra vertices $w_1,\ldots,w_t$ are present.
Of the $p$ permanent vertices, $k$ are the guards. Every vertex other than
a guard has a fixed set of $r$ ordinary contacts when present.
Each guard has a separate set of $r$ ordinary contacts for each state and uses
only that set. We assign \emph{all} these potential contacts simultaneously.
An \emph{occurrence} of a reserve is any potential contact to it, including
a special one. The unit end of a special contact is fixed by the orientation
of the route, as specified in Section~\ref{sec:rule}. In particular, all the choices at a
guard count as occurrences
simultaneously, even though only one set is present. Distances are measured between the
corresponding units in $H$.
Two occurrences of distinct reserves within distance $r$ form a \emph{meeting}.

\begin{lemma}\label{contacts}
Occurrences of one reserve can be made more than $2r$ apart, with at most one
meeting per pair of distinct reserves. In any one set of $r$ choices at a vertex,
at most two lead to a reserve with another occurrence within distance $r$ of a
specified unit or, alternatively, of any occurrence of a specified reserve.
Meetings and occurrences near a given unit can be found or ruled out in time
polynomial in $\ell$.
\end{lemma}
\begin{proof}
Colour label $g$ by the $r$ integer sums $\sum_j g_j j^d$ for $0\le d<r$,
using digits $0,\ldots,r-1$. These take $O_{k,C}(\log\ell)$ bits. Labels differing
in at most $r$ coordinates have different colours unless equal, by the
Vandermonde matrix on the differing coordinates.

Encode each ordinary contact by a positive integer $x$ recording this colour,
the position and clique numbers, the block and vertex numbers, the
state index of the contact set at a guard (a fixed dummy value elsewhere)
and the number of the choice within the set. Use fixed widths and a leading one. Special contacts
have $x=0$. Each record has $O_{k,C}(\sqrt\ell)$ bits by Section~\ref{sec:capacity}.
Concatenate the fixed-width
binary expansions of $x,x^2,x^3$, repeat each bit $2r+1$ times and pad with
zeros to length $\ell$ to obtain $T(x)$. The repeated digits fit since they occupy
only $O_{k,C}(\sqrt\ell)$ coordinates. Assign the contact to $g+T(x)$,
coordinatewise modulo $r$. Thus a special contact goes to its owner.

If two occurrences of the same reserve are within distance $2r$, their
$T$-vectors differ in at most $2r$ places. Repetition gives equal records
and equal labels. These identify a unique ordinary contact, and distinct
sites are too far apart. To find an occurrence near a unit, list its radius-$r$
ball. At each label subtract the label from the reserve, read $x$ from the first
part and verify the whole vector and address, checking the site for $x=0$.

In a meeting of $a,c$ with records $x,y$, the difference $a-c$ determines
$x-y$ and $x^2-y^2$. Each step of $H$ changes at most one label coordinate,
so $a-c$ agrees with $T(x)-T(y)$ outside at most $r$ coordinates.
Take the majority in each group of copies, read the signed digit
differences in $\{-1,0,1\}$ and sum with binary weights over the integers.
Equal nonzero records would give equal colours at labels differing in at most
$r$ coordinates, hence equal labels and $a=c$. Two zero records would require
two nearby sites. Thus $x\ne y$, and division of $x^2-y^2$ by $x-y$ gives
$x+y$. Both records are determined. For a nonzero record, say $x$, the
label $a-T(x)$ and the record identify a unique contact. Verify it and search
its radius-$r$ ball for $c$. Any failure of decoding or verification rules
out a meeting. This proves both uniqueness and the search bound.

Finally, let $g$ be the label of the given vertex and $a$ the target reserve
or target unit label. A bad choice with record $x$ has another occurrence
with record $y\ne x$ near a target with record $h$ (take $h=0$ for a unit).
The vector $a-g$ agrees with $T(x)+T(h)-T(y)$ outside at most $r$
coordinates. Thus it determines
\[
                  x^j+h^j-y^j,\qquad j=1,2,3,
\]
since the signed digits $-1,0,1,2$ are distinct modulo $r$. For another bad choice
$(x',h',y')$ the triples $(x,h,y')$ and $(x',h',y)$ thus have equal first
three power sums and hence the same multiset of entries by Newton's identities.
Since a nonzero record and its reserve identify a unique contact,
$x'\ne y'$. Consequently $x'\in\{x,h\}$, proving the two-choice bound.
\end{proof}

\section{How a ring records choices}\label{sec:rings}

In a clean unit a cycle must make a sequence of binary choices. We force the selected signs to
alternate, using the signed degree count of Jooken~\cite[proof of Lemma~11]{jhigh}. The
restriction on path ends below is related to~\cite[Lemma~4]{jbip}.

\subsection{Two ways through a block}\label{sec:block}

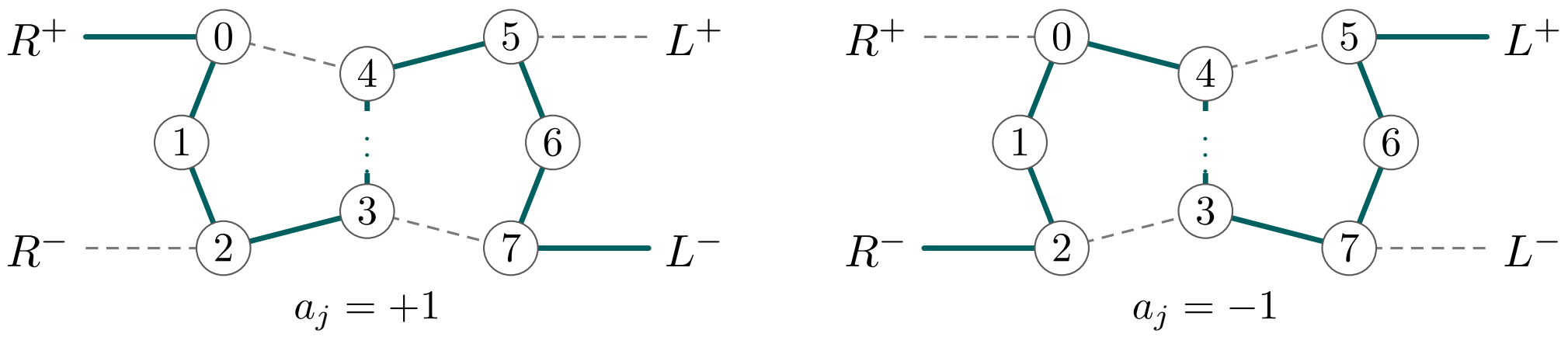
\begin{figure}[htbp]
\centering
\begin{tikzpicture}[x=1.02cm,y=.9cm,
 vert/.style={circle,draw=black!65,fill=white,inner sep=0pt,minimum size=4.6mm,font=\small},
 used/.style={draw=teal!75!black,line width=1.3pt,line cap=round},
 unused/.style={draw=black!52,densely dashed,line width=.6pt}]
\foreach \xshift/\sign in {0/+,7/-}{
\begin{scope}[shift={(\xshift,0)}]
\foreach \v/\a/\b in {0/0/1,1/-.35/0,2/0/-1,3/1.2/-.65,4/1.2/.65,5/2.4/1,6/2.75/0,7/2.4/-1}
 \coordinate (p\v) at (\a,\b);
\draw[used] (p0)--(p1)--(p2) (p3)--node[fill=white,inner sep=0pt,font=\scriptsize,text=teal!70!black] {$\vdots$} (p4) (p5)--(p6)--(p7);
\ifdim\xshift pt=0pt\relax
 \draw[used] (-1.15,1)--(p0) (p2)--(p3) (p4)--(p5) (p7)--(3.55,-1);
 \draw[unused] (-1.15,-1)--(p2) (p0)--(p4) (p3)--(p7) (p5)--(3.55,1);
\else
 \draw[unused] (-1.15,1)--(p0) (p2)--(p3) (p4)--(p5) (p7)--(3.55,-1);
 \draw[used] (-1.15,-1)--(p2) (p0)--(p4) (p3)--(p7) (p5)--(3.55,1);
\fi
\foreach \v in {0,...,7} \node[vert] at (p\v) {\v};
\node[left] at (-1.15,1) {$R^+$};
\node[left] at (-1.15,-1) {$R^-$};
\node[right] at (3.55,1) {$L^+$};
\node[right] at (3.55,-1) {$L^-$};
\node[font=\small] at (1.2,-1.6) {$a_j=\sign 1$};
\end{scope}}
\end{tikzpicture}
\caption{The two ways to traverse $X_j$ in a clean unit. The solid edges include the links to
$J_j$ on the left and $J_{j+1}$ on the right. The sign $a_j$ is read on the left.
In both drawings the segment between $3$ and $4$ represents the entire
path through the guards and the $t$ optional vertices.}
\label{switchfig}
\end{figure}

In cyclic block order, block $j$ consists of a square $J_j=K_{2,2}$ with
classes $\{L^+,R^+\}$ and $\{L^-,R^-\}$, and a connector $X_j$.
To form $X_j$, take the path $0,1,\ldots,7$ with chords $04,37$ and replace
$34$ by the path
\[
         3,g_1,\ldots,g_k,w_t,\ldots,w_1,4 .
\]
The $w$-sequence is empty for $t=0$. Thus the block has $p+t$ vertices.
The operation in Figure~\ref{fig:step} inserts $w_{t+1}$ between $g_k$ and
its successor, which is $w_t$ if $t>0$ and $4$ otherwise. The two pairs of
links below use $R^\pm$ in $J_j$ and $L^\pm$ in $J_{j+1}$ (Figure~\ref{switchfig}).
\[
 \begin{array}{c|cc}
  + &R^+0&7L^-\\
  - &R^-2&5L^+
 \end{array}
\]
These links and the edges of the squares and connectors form the ring.
A square used as a \emph{visit} of sign $\sigma$ has two designated edges, one
at $L^\sigma$ and one at $R^\sigma$. A list consists of distinct visits and joins each $R^\sigma$ to
the next $L^{\sigma'}$ by a designated edge. A closed list returns to its start. An open list
has a special contact at each free end. Each visit is on one list. There
are no further edges except ordinary contacts and the extra edges at $z$.

Call a unit \emph{clean} for a cycle if the cycle covers it and uses no edge
from it to a reserve, including any extra edge at $z$.

\begin{lemma}\label{alternation}
In a clean unit of a cycle visiting at least two units, each visit uses both
designated edges or neither. Call the former selected. Their signs alternate
cyclically. Conversely, any such selection can be completed to degree two
inside the unit, with either perfect matching available at every selected square.
\end{lemma}
\begin{proof}
The paths $0,1,2$, $5,6,7$ and the entire displayed path from $3$ to $4$ are forced
by their internal vertices, since these have no available edges outside
their paths in a clean unit. If the path from $3$ to $4$ attached at both ends
to the same one of the other paths, it would close a cycle inside $X_j$.
Thus the two attaching edges are $23,45$ or $37,04$, leaving $0,7$ or $2,5$
for the links. Both traversals work for every state. Write $a_j=\pm1$ for the pair chosen at $X_j$.

Exactly two links meet $J_j$, so its cut forces zero or two designated edges.
Subtract the degree sum on the negative class from that on the positive class.
Internal edges cancel, giving $a_j-a_{j-1}=0$ at an unselected square and
$a_j-a_{j-1}=-2\sigma$ at a selected visit, since the links contribute
$a_j-a_{j-1}$ and the two designated edges contribute $2\sigma$.
The sign therefore changes from $\sigma$ to $-\sigma$ at a selection, proving
cyclic alternation.
Conversely, switch from $\sigma$ to $-\sigma$ at each selection, using either
constant sign for an empty selection. An unselected square has its links in
opposite classes and can be spanned by a path. At a selected square the links
meet the two vertices of class $-\sigma$, so either perfect matching works.
\end{proof}

\subsection{Lists and a single test for bits}\label{sec:rule}

At each unit and each index $i$ reserve $b$ places for Boolean variables.
The visits representing a variable form one segment of a list in the unit.
In a clean unit the two ends of an edge joining consecutive visits must agree
on its use. Hence by Lemma~\ref{alternation} the whole segment has a common
selection bit. This bit also specifies the use of its two end edges, even if
one leads to a unit that is not clean. Before choosing the tests we specify
which variables are represented on each list.
\begin{enumerate}[label=(\roman*)]
\item Local variables include an activation bit $v_i$ and input bits describing
a deletion plan. Each has its own closed list. The variable $v_i$ has two
additional visits, a positive one at the last square of sector $i$ and a
negative one at selector $i$.
\item For each incident edge of $H$, provide a separate shared copy of $v_i$
and of each input bit. Each such closed list goes through the two endpoint
units in turn, crossing twice.
\item For each route of index $i$ through the unit provide a variable on an
open list following that route. At each end site use the first two squares
of its sector with ring signs $+,-$. Put them first in list order at the
initial site and last, in reverse order, at the final site. The
first square then carries the special contact at $L^+$ or $R^+$, respectively.
All other initial pairs are left without visits.
\end{enumerate}
Each remaining place has its own local closed list. The places for $v_i$
and the input bits come first. Then come the shared copies and route
variables in address order, then the other local places. The input width
is fixed in Section~\ref{sec:reports}. The activation, input, shared and route variables together
need only polynomially many places. Each variable, including an unused one,
will have visits.

Index the six-block packets in each sector by all ordered triples $(u,x,y)$
of its $b$ variables in lexicographic order, allowing repetition. In each packet
choose one row below as the order of visits around the ring. Each entry $x^\pm$
denotes a fresh visit of the list for $x$ with the indicated sign.
\[
\begin{array}{c|cccccc}
\text{test }u=x+y &u^+&x^-&y^-&u^+&x^-&y^-\\
\text{no test}    &u^+&u^-&x^+&x^-&y^+&y^-
\end{array}
\]
The equation is over the integers. If it holds, the first row contributes
zero or more pairs $+,-$. If it fails, there are two equal consecutive selected
signs within that row. The second row always contributes pairs $+,-$.
Indeed each half of the test row selects $u$ positive and $x+y$ negative
signs, in that order. Two negatives are adjacent, and a lone sign repeats
in the second half.

\begin{lemma}\label{packets}
For any packet we can list in polynomial time at most six other packets
containing all its possible neighbours along designated edges between squares.
This list is independent of which tests are imposed.
\end{lemma}
\begin{proof}
Within each segment use packet order, then occurrence order within
each packet, with the stated convention at sites. For $v_i$ put its two
additional visits last. Both rows give the same multiset of variables.
All occurrences of a variable in one packet are consecutive on its list,
even when that variable appears several times in the triple. It therefore
has at most two neighbouring packets on that list. There are at most three
variables in a packet.

For each variable, find the preceding and following triples containing it.
For each of the three possible coordinates occupied by the variable, the
two free coordinates give a sorted array of $b^2$ triples. Binary search in
these three arrays takes $O(\log b)$ comparisons. At the ends use the fixed
order of segments, including the additional visits at sites and selectors.
This procedure is independent of the order of visits within each packet.
\end{proof}

\section{Choosing repairs and routes}\label{sec:plans}

A plan starts from a set $S$ of $k$ distinct potential vertex addresses, excluding $z$
in the path version. Put $O=S\cap\lbl$. The following procedure uses potential
contacts throughout, even those absent in the current state of a block.

\subsection{Protected intervals and state reports}\label{sec:reports}
For each unit vertex in $S$, mark its packet and the at most six other
packets given by Lemma~\ref{packets}. Mark also the packet of each
occurrence from $O$ within distance $r$ of
a unit with an initial mark, and both packets of every meeting within $O$.
Let $U$ be the units with a mark. Every occurrence from $O$ within distance $r$
of $U$ is now marked. Indeed, a newly marked unit contains a marked occurrence
from $O$, and every other such occurrence nearby forms a meeting with it.
Each of at most $7k$ initial marks accounts for at most $k$ nearby
occurrences from $O$, by separation. Each pair in $O$ has at most one
meeting. Thus at most
\[
             7k+7k^2+2\binom{k}{2}\le 11k^2
\]
packets are marked. Protect each such packet and its two cyclic neighbours.
Take as active index $i$ the least index whose support is everywhere unprotected,
possible since at most $33k^2<r$ packets are protected. Each maximal interval
of protected packets has unmarked first and last packets.

A \emph{report} gives the $k$ addresses of $S$ and a state $t$ for each block
in these intervals, in address order. Compute the intervals from $S$ using
all potential contacts, before reading any of the states. There are at most
$6\cdot33k^2=198k^2$ protected blocks. Allocate that many state fields and
pad unused fields with zeros. A vertex address specifies either a reserve
or a unit, a block number and a permanent vertex number. All fields have
fixed widths for the layout, giving $O_{k,C}(\ell)$ input bits in total. A report is valid
if the addresses are in range
and strictly increasing, the state entries lie in $\{0,\ldots,Cp\}$, the padding is
correct and all deleted vertices exist in the reported states. As before
$z$ is excluded in the path version. No other state is needed. For an actual
deletion set the true states always supply a valid report.

\subsection{Repair edges}

Each valid report determines a plan by the following rules. Until we compare
the report with the graph, \emph{surviving} means present in the reported
state and outside $S$. Only vertices in protected blocks require this
interpretation.
We shall select visits only in the active support. In its sector all selected
signs before the last square come in pairs $+,-$, followed by $+$ at the last
square and $-$ at the selector. Thus the links across any protected interval
are determined by $i$ alone. By Lemma~\ref{alternation}, the sign is negative from that last square
to the selector and positive from the selector back to the beginning of
the active sector. Every protected interval lies in one of these two arcs.

For an interval from block $a$ to block $d$, retain the prescribed link
from $X_{a-1}$ to $J_a$ and that from $X_d$ to $J_{d+1}$. Discard the ring
edges internal to the interval. Inside it the two ends of the retained links survive. Require one
ordinary contact at each of those two ends and two at every other surviving
vertex, using the reported states. An interval with $h$ survivors needs $2h-2>0$
contacts since its boundary packets are unmarked. Every surviving vertex in a marked packet
needs two. The same holds
for every surviving neighbour of a deleted unit vertex along a ring edge
or a designated edge between squares. Indeed, list neighbours are marked, and ring
neighbours are protected.
The two single requests are in $J_a$ and $X_d$. Both boundary blocks are
intact and the links to the interior meet $X_a$ and $J_d$, so neither
single request is at a ring neighbour of a deleted vertex. Every surviving guard in a
protected block also needs two, since no link meets a guard.

Call the chosen contacts repairs and their reserve ends $A$. We require distinct
ends outside $O$, avoiding $z$ when present. Since a packet has at most $6M$ vertices and
$|U|\le11k^2$, throughout
the choice of repairs we have
\[
 |A|\le 2\cdot33k^2\cdot6M=396Mk^2,\qquad
              |A|+|U|+3k+1< r/10 .
\]
\begin{lemma}\label{meet}
We can choose the repairs so that in every meeting within $A\cup O$
each occurrence from $A$ is its repair and each occurrence from $O$ lies
in a marked packet.
\end{lemma}
\begin{proof}
Process requests in address order, using the set of ordinary contacts for
the reported state at a guard. Exclude $O\cup A$ and $z$ from the available
set of $r$ choices. Exclude also any choice whose reserve has another occurrence
within distance $r$ of $U$ or of any occurrence from $O\cup A$. By
Lemma~\ref{contacts} at most $1+3(k+|A|)+2|U|<r$ choices are lost.
Take the first remaining one.

Consider a meeting between two chosen reserves. The later one must occur
at its repair, by the exclusion involving the earlier one. The earlier one
must then occur at its repair by the exclusion involving $U$. In a meeting
with a deleted reserve, the chosen reserve again occurs at its repair,
so the other occurrence is within distance $r$ of $U$ and hence marked.
Meetings within $O$ were marked explicitly.
\end{proof}

\subsection{Choosing the routes}\label{sec:routes}

Call the end sites of chosen routes \emph{used}. We need zero used sites
per reserve in $O$, one in $A$ and two elsewhere. Each interval gives an
even number of repairs, so pair the elements of $A$ in order. Give each
pair a distinct symbol absent from the last coordinates of $A\cup O$, taking
the least available at each step. This works since $|A|/2+|A|+k<r$.

For each pair, change the first label's last coordinate to its symbol,
then match the other coordinates to the second label in order, skipping
equal entries. Finally change the last coordinate to its target. These
simple paths are disjoint and their interiors avoid $A\cup O$. Take their
edges and add a repeated pair at every label outside $O$ and off the paths.
Counting each repeated pair twice gives the required incidences.

For each resulting pair take the first alternative of index $i$ with both
sites outside $U$ and no occurrence from $A\cup O$ within distance $r$ of
either site, except its own special contact if its owner is in $A$.
At either end, at most $|U|$ alternatives have their site in $U$.
Each other reserve in $A\cup O$ rules out at most one alternative by
uniqueness of its meeting with the owner. The owner's other occurrences
are too far away. Thus fewer than $r$ alternatives are excluded, since
$2(|U|+|A|+k)<r$. Distinct routes have disjoint sets of sites.

\section{Realizing the plans and proving the theorem}\label{sec:finish}

\subsection{One choice of the lists for all states}

\begin{lemma}\label{realize}
The tests can be fixed once for all block states so that the following hold.
\begin{enumerate}[label=(\alph*)]
\item For every valid report one can select whole lists. The selected open
lists follow exactly the chosen routes. For each edge of $H$ a selected
closed list joins the active sectors at its ends. In each unit all selected
visits are in the active support, with signs $+,-$ in pairs before the last
square of the sector, then $+$ there and $-$ at the selector.
\item On a cycle visiting at least two units, each clean unit determines a valid
plan and uses exactly its designated edges there. Adjacent clean units determine
the same plan. The reported states need not yet be correct.
\end{enumerate}
\end{lemma}
\begin{proof}
For a given unit and index check that the input is a valid report as
defined in Section~\ref{sec:reports} and has that active index. Also compute, for each route
of this index through the unit,
whether it is chosen, returning zero for a rejected input. For fixed $k,C$ this is one
polynomial-time algorithm, with $\ell$ in unary,
the parameter $b$, the version, the unit address, the index and the report
as inputs. The total input length is $O_{k,C}(\ell)$. Lemma~\ref{packets}
locates the initial marks independently of the circuit being constructed. Lemma~\ref{contacts}
then gives all further marks. Sorting the protected packets determines
the intervals and the active index. Each repair request takes at most $r$
trials, using the same meeting and ball searches. To test one route
compute the $|A|/2$ paths of length at most $\ell+1$, checking membership
of the pair or the rule for repeated labels, then try at most $r$ alternatives.
There is no need to scan all labels or all packets.

These tests have Boolean circuits of size polynomial in $\ell$ by the usual
time-to-circuit simulation~\cite[Section~6.1]{ab}. Each time step of a single-tape machine
uses a row of cells with a constant-size update at each cell. Fix the unit, index
and common layout parameters in the circuit. The reported states remain inputs.

It suffices to implement AND and NOT using the test $u=x+y$ from
Section~\ref{sec:rule}. Enforce $o=0$ by $o=o+o$, and equality by $u=x+o$. For each input
$x$ require $v_i=x+\bar x$ with a fresh bit $\bar x$. Use $v_i$ for the
constant one and impose $v_i=x+d$ for a NOT gate with output $d$.
For $d=x\land y$ impose
\[
                x=d+e,\qquad y=d+f,\qquad h=e+f
\]
with fresh bits $e,f,h$. Indeed $d$ is at most both inputs and the two
remainders cannot both be one. Thus the gate output and the auxiliary bits are determined uniquely.
With $v_i=1$ the input bits are free and all gates evaluate normally.
With $v_i=0$ the input bits and their auxiliary bits vanish, and induction
in gate order gives zero at every gate.

Require the acceptance output to equal $v_i$, the route variables
to equal the route outputs, and shared copies to equal their local bits.
There are only polynomially many neighbours, input bits, gates and
routes through the unit. Hence the needed variables, including all auxiliary
bits, fit in the $b$ places for sufficiently large $\ell$. For every unused
place $x$ impose $x=x+x$. Set a packet to its test row precisely when its
ordered triple is required, using the other row for every remaining triple. This completes
the lists independently of all states. There is no circular
dependence, since the algorithm uses the neighbouring packets fixed in
Section~\ref{sec:rule} and never needs the order within a packet.

For a valid plan use its input and gate values at the active index and zeros
elsewhere. Select the lists of value one. The shared copies of the active bit
join adjacent sectors and the packet rules give the required signs. Conversely,
by Lemma~\ref{alternation} every test in a clean unit holds. Two active indices
would put two successive negative selections among the consecutive selectors.
With no active index, all inputs, gate values and shared and route bits vanish,
so the cycle cannot leave that clean unit. Hence exactly one index is active.
Its acceptance output is one, so the input gives a valid report with
that active index. The report determines all selected visits there. For adjacent clean
units, each crossing edge of a shared list has the same use at its two
ends. The equality tests therefore give the same active index and the same
input bits, including every reported state.
\end{proof}

\subsection{Hamiltonicity after deletions}

\begin{lemma}\label{factor}
For every assignment of states and every admissible $S$, the graph $Y-S$
is Hamiltonian.
\end{lemma}
\begin{proof}
All the resulting graphs are simple. The contacts at a vertex have distinct
reserve ends by separation. Each square vertex has at most one designated edge,
and no ring edge joins distinct squares. At $z$ only missing edges are added.

Report the true states on the protected intervals. Use the chosen repairs and
the designated edges on the selected lists of Lemma~\ref{realize}. Every repair has
surviving ends. The selected designated edges avoid
$S$ since the active support is intact and no site owned by $O$ is used.
Each surviving reserve receives degree two by the site counts.

Choose link pairs as if every ring were intact, as in
Lemma~\ref{alternation}. By Section~\ref{sec:plans} they agree with the
prescribed boundary links. Retain only
these links at the boundary of each protected interval and no internal
ring edges there. The repairs give every surviving interval vertex degree two.
Outside the intervals use the connector paths and complete each square as in
Lemma~\ref{alternation}. This gives a $2$-factor $F_S$.

Let $F_S^*$ be obtained from $F_S$ by completing each selected square.
Each active sector is intact and connected in $F_S^*$, since consecutive
squares are joined through their connectors, and each square contains a
spanning path or all four edges. All active sectors lie in one component by
the selected shared lists and the connectivity of $H$. The same argument
along the ring includes every unit without protection. Every surviving reserve has a used
site outside $U$ and is
joined to such a ring by its special contact. Each surviving interval vertex
has a repair to a reserve. Each maximal run of unprotected blocks in a ring
with intervals is connected in $F_S^*$ and attaches by a retained link.

Thus $F_S^*$ is connected. If the current factor has several cycles,
some missing edge of a selected square joins distinct cycles. Its two
matching edges therefore belong to different cycles. Deleting them opens
two paths, which the other matching joins into one cycle. Since the squares
are disjoint, completing them after each switch still gives $F_S^*$.
Repetition produces a Hamilton cycle.
\end{proof}

\subsection{Excluding longer cycles}\label{sec:upper}

\begin{lemma}\label{upper}
For every assignment of states, every cycle of $Y$ misses at least $k$ vertices.
\end{lemma}
\begin{proof}
Suppose a cycle $Z$ of $Y$ misses fewer than $k$ vertices. It visits every unit.
Colour the units that are not clean red. At most $k-1$ units contain a missed
vertex and at most $2R$ send a cycle edge to a reserve. Take $Q$ from
Lemma~\ref{giant}. All units of $Q$ give the same plan by
Lemma~\ref{realize}. Write $S,O,A,U$ for its data. It is important here
that $S$ may still contain a vertex absent from the actual graph.

For each component $D$ of $H-Q$, let $f_D$ count the edges of $Z$ from its
units to reserves, and let $a_D$ count its used sites.

\begin{claim}\label{cl:parity}
No site in $Q$ is used, and $f_D\equiv a_D\pmod2$ for every component $D$ of $H-Q$.
\end{claim}
\begin{proof}
Compare $Z$ with just the designated edges of the selected lists, including
the special contacts. All these edges exist independently of the states,
since their unit ends are on permanent squares. For any union of units, the
number of these edges crossing its boundary is even, as each selected visit
has two designated edges. The number of edges of $Z$ crossing the boundary is also even. The inter-unit
edges crossing the boundary agree for a single unit of $Q$ by
Lemma~\ref{realize}, and for $D$ because every outside neighbour of $D$
belongs to $Q$. The numbers of edges to reserves thus agree modulo two.
A unit of $Q$ sends no cycle edge to reserves and has at most one special
contact, so no site in $Q$ is used. For $D$ we get $f_D\equiv a_D\pmod2$.
\end{proof}

\begin{claim}\label{cl:diam}
Each component of $H-Q$ has diameter less than $r$ and at most one used site.
\end{claim}
\begin{proof}
Every red unit in $D$ either contains a missed vertex or contributes to $f_D$.
By Lemma~\ref{giant} the diameter and number of positions of $D$ are at most
$f_D+k-1$. If $a_D\ge2$, connectivity requires all $r+1$ nonroot positions
on each used site's branch, so $(r+1)a_D\le f_D+k-1$ and $f_D-a_D\ge2r-k+1$.
For $a_D\le1$ the difference $f_D-a_D$ is nonnegative by parity. By Claim~\ref{cl:parity}
all $2R-2|O|-|A|$ used sites lie outside $Q$.
Each reserve has at most two incidences on $Z$, so
\[
      0\le \sum_D(f_D-a_D)\le 2|O|+|A|<r-k.
\]
This rules out the first case and gives $f_D+k-1\le2|O|+|A|+k<r$ since $a_D\le1$.
\end{proof}

\begin{claim}\label{cl:force}
Every prescribed repair belongs to $Z$ and has its unit end in a component
without a used site. Every other edge of $Z$ from such a component to a
reserve goes to $O$. Each edge of $Z$ at $O$ ends in a marked packet.
\end{claim}
\begin{proof}
Write $W=\lbl\setminus(A\cup O)$, containing $z$ when present. The $2|W|$
sites used by $W$ lie in distinct components. Each such component needs a cycle edge to a reserve
by parity, and no such edge can go to $A\cup O$ by the choice of routes
and Claim~\ref{cl:diam}. Even in the path version, any extra edge ends
at $z\in W$ when directed from a unit to a reserve. Thus all $2|W|$ possible
incidences at $W$ are exhausted, one per component containing a used site
owned by $W$. This also excludes edges between reserves, which could only
occur at $z$.

In each component with a used site owned by $A$, the only remaining possibility
for an edge to a reserve is the special contact there, by the site
condition in Section~\ref{sec:routes}. Such an edge is required by parity.
Thus each reserve of $A$ lies on $Z$ and has exactly one further
edge on $Z$. These further edges and all edges at $O$ go to components without
used sites. Pair them within each component by parity. Each pair comes from
distinct reserves by separation and forms a meeting by the diameter bound.
These are meetings in the full system of potential contacts.
Lemma~\ref{meet} implies that \emph{every prescribed repair is
on $Z$}, and that every edge of $Z$ at $O$ ends in a marked packet.
\end{proof}

In particular, each unit containing an address of $S$ has a protected
interval with a prescribed repair. By Claim~\ref{cl:force} this repair is
present on $Z$, so the unit is outside $Q$ and its component has no used site.
We can now check the reported states without assuming that $S$ is an actual
set of vertices.
Every guard outside $S$ in a protected block has two prescribed repairs,
neither ending at $z$. By Lemma~\ref{contacts} its contact sets for
different states are disjoint. Since both repairs are on $Z$, even one
such guard certifies the reported state of its block.

If a protected block has an incorrect reported state, $S$ must contain
all its $k$ guards. As $|S|=k$, these guards constitute $S$.
These vertices are present and $O$ is empty. Their unit lies in a component
without a used site, where all cycle edges to reserves are repairs and hence
avoid $S$. The guards form a consecutive path. The neighbour $3$ of $g_1$ is present
in every state and has two forced repairs, being in a marked packet. Consequently
at most one edge of $Z$ can leave $S$, the edge at $g_k$ towards its actual
successor. This is impossible since $Z$ meets both sides of the cut and must
cross it at least twice.

Every reported state is therefore correct. Each unit vertex specified by $S$ lies
in a marked packet, so the validity check in Section~\ref{sec:reports} now
ensures that $S$ is an actual $k$-set.
Every edge of $Z$ at $O$ must end in $S$, since a surviving vertex of a
marked packet already has two forced repairs. In the other direction, a cycle edge from a
deleted unit vertex to
a reserve must end in $O$ by Claim~\ref{cl:force}, since a repair avoids $S$.
Every surviving unit neighbour of a deleted unit vertex has two forced repairs.
Thus $Z$ has no edge across the cut of $S$, although it meets both sides
since $|V(Y)|>2k$ and it misses fewer than $k$ vertices. This is a contradiction.

\end{proof}

\subsection{The two constructions and the successive orders}

\begin{proof}[Proof of Theorem~\ref{main}]
Choose $n$ large enough in terms of $k,C$ for the preceding estimates in both
versions. For each assignment of states write $m=|V(Y)|-\delta$. In the cycle
version, Lemmas~\ref{factor} and~\ref{upper} show that $Y$ has circumference
$m-k$ and that $Y-S$ is Hamiltonian for every $k$-set $S$. Thus $Y\in\Gamma(k,k)$.

In the path version, $Y-z$ has order $m$. For any $k$-set $S\subseteq V(Y-z)$,
deleting $z$ from a Hamilton cycle of $Y-S$ leaves a spanning path of
$(Y-z)-S$. Conversely, closing a longest path of $Y-z$ through $z$ gives a cycle
of $Y$ with one more vertex than the path. By Lemma~\ref{upper} the path
has at most $|V(Y)|-k-1=m-k$ vertices. Hence $Y-z\in\Pi(k,k)$.

For each version, start with states satisfying
\[
                   \sum_{j=1}^{B_b}t_j=n+\delta-R-pB_b ,
\]
where the blocks are numbered globally in address order. By
Section~\ref{sec:capacity} the right side lies between $0$ and $CpB_b$.
Every integer in that range is attainable by filling blocks in order,
with at most one partially filled block. Give the initial output graph
the labels $1,\ldots,n$. Increase one state below $Cp$ at each step until
the output has order $Cn$. The capacity bound guarantees that such a block
is available at each step. Give the new vertex label $m+1$ when the current
order is $m$. These labels do not affect the permanent addresses used in the
construction.

All lists, tests and potential contact sets remain fixed throughout. In the
output graph only the edge immediately after $g_k$ is subdivided, the new
vertex receives its ordinary contacts, and the $k$ guards of that block
switch contact sets. In the path version all edges incident with $z$ are
absent from both outputs. Thus at most $(2k+1)r+3$ edges change, including
the edges incident with the new vertex. With $K_m$ the set of guards of the
changed block, we have
\[
            G_{m+1}[\{1,\ldots,m\}\setminus K_m]=G_m-K_m.
\]
The lower bound in Section~\ref{sec:step} proves optimality.
\end{proof}

\section{Acknowledgements}
This research was supported by the NSFC under grant number 12401447.
Generative AI tools were used to assist in exploring proof strategies, simplifying proof methods, and drafting and revising this manuscript. The authors checked and revised the manuscript, verified all mathematical arguments and results, and take full responsibility for its content.
Further improvements to the exposition, including a more detailed presentation of some arguments, are in progress.


\begin{thebibliography}{99}
\setstretch{1.0}
\setlength{\itemsep}{2pt}

\bibitem{ab}
S.~Arora and B.~Barak, \emph{Computational Complexity: A Modern Approach}, Cambridge University Press, 2009.

\bibitem{dirac}
G.~A.~Dirac, \emph{Some theorems on abstract graphs}, Proc. London Math. Soc. (3) \textbf{2} (1952), 69--81.

\bibitem{gallai}
T.~Gallai, \emph{Problem 4}, in \emph{Theory of Graphs} (P.~Erd\H{o}s and G.~Katona, eds.), Proc. Colloq., Tihany, 1966, Academic Press, New York, 1968, p.~362.

\bibitem{grwz}
J.~Goedgebeur, J.~Renders, G.~Wiener, and C.~T.~Zamfirescu, \emph{$K_2$-Hamiltonian graphs: II}, J. Graph Theory \textbf{105} (2024), 580--611.

\bibitem{grunbaum}
B.~Gr\"unbaum, \emph{Vertices missed by longest paths or circuits}, J. Combin. Theory Ser. A \textbf{17} (1974), 31--38.

\bibitem{jbip}
J.~Jooken, \emph{An infinite family of bipartite hypotraceable graphs}, preprint (2026), \arxiv{2611.23018}.

\bibitem{jhigh}
J.~Jooken, \emph{Hypohamiltonian and hypotraceable graphs of arbitrarily high connectivity}, preprint (2026), \arxiv{2612.27081}.

\bibitem{koz}
M.~Kashima, K.~Ozeki, and L.~Zhang, \emph{A note on Gr\"unbaum's conjecture about longest cycles and paths}, preprint (2026), \arxiv{2602.19669}.

\bibitem{kkps}
G.~O.~H.~Katona, A.~V.~Kostochka, J.~Pach, and B.~S.~Stechkin, \emph{Locally Hamiltonian graphs}, Mat. Zametki \textbf{45} (1989), no.~1, 36--42 (in Russian). English translation in Math. Notes \textbf{45} (1989), 25--29.

\bibitem{thom74}
C.~Thomassen, \emph{Hypohamiltonian and hypotraceable graphs}, Discrete Math. \textbf{9} (1974), 91--96.

\bibitem{thom76}
C.~Thomassen, \emph{Planar and infinite hypohamiltonian and hypotraceable graphs}, Discrete Math. \textbf{14} (1976), 377--389.

\bibitem{thom78}
C.~Thomassen, \emph{Hypohamiltonian graphs and digraphs}, in \emph{Theory and Applications of Graphs} (Y.~Alavi and D.~R.~Lick, eds.), Lecture Notes in Math. \textbf{642}, Springer, Berlin, 1978, 557--571.

\bibitem{va}
S.~A.~van Aardt, A.~P.~Burger, M.~Frick, B.~Llano, and R.~Zuazua, \emph{Infinite families of 2-hypohamiltonian/2-hypotraceable oriented graphs}, Graphs Combin. \textbf{30} (2014), 783--800.

\bibitem{walther}
H.~Walther, \emph{\"Uber die Nichtexistenz eines Knotenpunktes, durch den alle l\"angsten Wege eines Graphen gehen}, J. Combin. Theory \textbf{6} (1969), 1--6.

\bibitem{cz1}
C.~T.~Zamfirescu, \emph{$K_2$-Hamiltonian graphs: I}, SIAM J. Discrete Math. \textbf{35} (2021), 1706--1728.

\bibitem{cz23}
C.~T.~Zamfirescu, \emph{On a conjecture of Gr\"unbaum on longest cycles}, European J. Combin. \textbf{114} (2023), article 103791.

\bibitem{tz}
T.~Zamfirescu, \emph{On longest paths and circuits in graphs}, Math. Scand. \textbf{38} (1976), 211--239.

\end{thebibliography}
\end{document}